\documentclass[11pt,twoside]{amsart}
\usepackage{amsmath,amsfonts,amsthm,amssymb,mathtools,bm}
\usepackage{xcolor,enumitem,indentfirst,microtype}
\usepackage[english]{babel}
\usepackage[noadjust]{cite}
\usepackage[colorlinks=true,hypertexnames=false,linkcolor=blue,anchorcolor=red,
  citecolor=blue,urlcolor=black,linktocpage,pdfpagelabels,bookmarksnumbered,
  bookmarksopen]{hyperref}
\usepackage[hyperpageref]{backref}
\usepackage[colorinlistoftodos]{todonotes}
\hypersetup{pdftitle={Nonlinear Schroedinger equations with point interaction:
  indefinite problems (version 18)}}

\newcommand{\R}{\mathbb{R}}
\newcommand{\C}{\mathbb{C}}

\newcommand{\RN}{\mathbb{R}^N}
\newcommand{\dx}{\mathrm{d}x}
\newcommand{\dr}{\mathrm{d}r}
\newcommand{\ii}{\mathrm{i}}
\newcommand{\eps}{\varepsilon}
\newcommand{\cg}{\mathcal{G}}
\newcommand{\Da}{D(-\Delta_\alpha)}
\newcommand{\Ha}{H^1_\alpha(\RN)}
\newcommand{\Har}{H^1_{\alpha,\mathrm{rad}}(\RN)}
\newcommand{\Hal}{H^1_{\alpha,\lambda}}
\newcommand{\lr}[1]{\langle #1\rangle}
\newcommand{\irn}{\int_{\RN}}
\newcommand{\weakto}{\rightharpoonup}
\newcommand{\M}{\mathcal{M}}
\newcommand{\Ne}{\mathcal{N}}
\newcommand{\T}{\mathcal{T}}
\DeclareMathOperator{\re}{Re}
\DeclareMathOperator{\im}{Im}
\DeclareMathOperator{\Span}{span}
\renewcommand{\le}{\leqslant}
\renewcommand{\leq}{\leqslant}
\renewcommand{\ge}{\geqslant}
\renewcommand{\geq}{\geqslant}

\numberwithin{equation}{section}
\allowdisplaybreaks

\usepackage{aliascnt}
\usepackage[capitalise,noabbrev]{cleveref}

\theoremstyle{plain}
\newtheorem{theorem}{Theorem}[section]
\crefname{theorem}{Theorem}{Theorems}

\newaliascnt{lemma}{theorem}
\newtheorem{lemma}[lemma]{Lemma}
\aliascntresetthe{lemma}
\crefname{lemma}{Lemma}{Lemmas}

\newaliascnt{proposition}{theorem}
\newtheorem{proposition}[proposition]{Proposition}
\aliascntresetthe{proposition}
\crefname{proposition}{Proposition}{Propositions}

\newaliascnt{corollary}{theorem}
\newtheorem{corollary}[corollary]{Corollary}
\aliascntresetthe{corollary}
\crefname{corollary}{Corollary}{Corollaries}

\theoremstyle{definition}
\newaliascnt{definition}{theorem}

\aliascntresetthe{definition}
\crefname{definition}{Definition}{Definitions}

\theoremstyle{remark}
\newaliascnt{remark}{theorem}
\newtheorem{remark}[remark]{Remark}
\aliascntresetthe{remark}
\crefname{remark}{Remark}{Remarks}

\crefname{section}{Section}{Sections}
\crefname{subsection}{Subsection}{Subsections}
\crefname{figure}{Figure}{Figures}

\title[NLS with point interaction]{Nonlinear Schr\"odinger equations with point interaction:\\
indefinite problems}
\author[B. Bieganowski]{Bartosz Bieganowski}
\address[B. Bieganowski]{Faculty of Mathematics, Informatics and Mechanics,
University of Warsaw, ul.~Banacha 2, 02-097 Warsaw, Poland}
\email{\href{mailto:bartoszb@mimuw.edu.pl}{bartoszb@mimuw.edu.pl}}

\author[J. Mederski]{Jaros{\l}aw Mederski}
\address[J. Mederski]{Institute of Mathematics, Polish Academy of Sciences,
ul.~\'Sniadeckich 8, 00-656 Warsaw, Poland, and
Faculty of Mathematics and Computer Science,
Nicolaus Copernicus University, ul.~Chopina 12/18, 87-100 Toru\'n, Poland}
\email{\href{mailto:jmederski@impan.pl}{jmederski@impan.pl}}

\author[A. Pomponio]{Alessio Pomponio}
\address[A. Pomponio]{Dipartimento di Meccanica, Matematica e Management,
Politecnico di Bari, Via E.~Orabona 4, 70125 Bari, Italy}
\email{\href{mailto:alessio.pomponio@poliba.it}{alessio.pomponio@poliba.it}}

\author[J. Schino]{Jacopo Schino}
\address[J. Schino]{Neuromed Mediterranean University of Sciences and Technologies,
Via dell'Elettronica 1, 86077 Pozzilli (IS), Italy}
\email{\href{mailto:jacopo.schino@unineuromed.it}{jacopo.schino@unineuromed.it}}

\hypersetup{pdfauthor={Bartosz Bieganowski, Jaros{\l}aw Mederski, Alessio Pomponio, Jacopo Schino}}

\subjclass[2020]{Primary 35J20, 35Q55; Secondary 35J61, 58E05, 81Q10}
\keywords{Nonlinear Schr\"odinger equation, point interaction, indefinite functional,
Nehari--Pankov set, radial solutions}

\begin{document}

\begin{abstract}
We study standing waves of nonlinear Schr\"odinger equations with a point interaction at the origin
in dimensions two and three. We consider the stationary equation
$$-\Delta_\alpha u+\omega u=f(u)$$ for frequencies $0<\omega\le\omega_\alpha$, where $-\omega_\alpha<0$
is the negative eigenvalue of the point-interaction Laplacian $-\Delta_\alpha$.
In this range, the quadratic part of the energy functional is indefinite for $\omega<\omega_\alpha$
and nonnegative with a nontrivial kernel for $\omega=\omega_\alpha$. For a wide class
of focusing nonlinearities, we obtain infinitely many radial weak solutions and a minimizer of
the energy among all nontrivial radial weak solutions. All these solutions are singular at the origin.
\end{abstract}

\maketitle


\section{Introduction}\label{sec:intro}

We are concerned with standing waves of the nonlinear Schr\"odinger equation (NLS)
\begin{equation}\label{eq:NLS}
\ii\,\partial_t\Psi=-\Delta_\alpha\Psi-f(\Psi),\qquad (t,x)\in\R\times\RN,
\end{equation}
in dimension $N\in\{2,3\}$. Here $-\Delta_\alpha$ denotes the Laplacian with a point
interaction at the origin.
The parameter $\alpha\in\R$ specifies the self-adjoint extension
described in \cref{subsec:operator}. The NLS with a point interaction has been
proposed as an effective model for a Bose--Einstein condensate in the presence of defects or
impurities; see \cite{SM,SCMS} for the physical background. If the nonlinearity is gauge-equivariant,
the ansatz $\Psi(t,x)=e^{\ii\omega t}u(x)$ with $\omega\in\R$ turns \eqref{eq:NLS} into the stationary
equation
\begin{equation}\label{eq}
-\Delta_\alpha u+\omega u=f(u)\qquad\text{in }\RN.
\end{equation}

Before stating our results, we briefly describe the operator $-\Delta_\alpha$; the precise
definitions are recalled in \cref{sec:prel}. First, the functions
in the form domain $\Ha$ of $-\Delta_\alpha$, which we call the \emph{energy space}, need not be
regular at the origin: they are of the form
\[
u=\phi_\lambda+q(u)\,\cg_\lambda ,
\]
where $\lambda>0$, $\cg_\lambda$ is the Green's function of $-\Delta+\lambda$ on $\RN$, the
\emph{regular part} $\phi_\lambda$ belongs to $H^1(\RN)$, and the \emph{charge} $q(u)\in\C$ does
not depend on $\lambda$. As $x\to0$, $\cg_\lambda(x)$ behaves like $1/(4\pi|x|)$ if $N=3$ and like
$-\frac{1}{2\pi}\log|x|$ if $N=2$. Thus the charge measures the singularity of $u$ at the origin,
and $H^1(\RN)=\{u\in\Ha:q(u)=0\}$. The domain $\Da$ of $-\Delta_\alpha$ consists of the functions
$u\in\Ha$ such that $\phi_\lambda\in H^2(\RN)$ and $\phi_\lambda(0)=(\alpha+\xi_\lambda)q(u)$,
where $\xi_\lambda$ is the explicit constant given in \eqref{xi}. Second,  its essential spectrum is $[0,+\infty)$ and, if $N=2$, or if $N=3$ and
$\alpha<0$, there is exactly one negative eigenvalue $-\omega_\alpha$, where
\begin{equation}\label{eq:omega}
\omega_\alpha\coloneqq 
\begin{cases}
4e^{-4\pi\alpha-2\gamma} & \text{for } N=2 \text{ and } \alpha\in\R,\\
(4\pi\alpha)^2 & \text{for } N=3 \text{ and } \alpha<0,
\end{cases}
\end{equation}
and $\gamma$ is the Euler--Mascheroni constant. This eigenvalue is simple and its eigenfunction
is the positive function $\cg_{\omega_\alpha}$. If $N=3$ and
$\alpha\ge0$, then $-\Delta_\alpha$ has no negative eigenvalue, and we put $\omega_\alpha\coloneqq 0$.

We prescribe the frequency $\omega$ in \eqref{eq} and look for critical points of the
associated energy functional in the range $0<\omega\le\omega_\alpha$. In this range, the quadratic part of the energy
functional is not positive definite. If $f\ge0$ and $f\not\equiv0$ on $[0,+\infty)$, then
\eqref{eq} has no positive weak solutions. For a wide class of focusing nonlinearities, we obtain infinitely many radial singular weak solutions. Moreover, the energy attains
its minimum over the set of all nontrivial radial weak solutions.

To the best of our knowledge, this is the first work to prove the existence of infinitely many
 weak solutions of  \eqref{eq} in dimensions two and three for  a prescribed frequency $\omega\le\omega_\alpha$, and it does so in
the \emph{whole} range $0<\omega\le\omega_\alpha$: for every frequency in the indefinite range
$0<\omega<\omega_\alpha$ and also at the endpoint $\omega=\omega_\alpha$, where zero is an
eigenvalue of the linear part.

Let us now state our results precisely. We denote by $\lr{-\Delta_\alpha\cdot,\cdot}$ the
sesquilinear form associated with $-\Delta_\alpha$, which is defined on the energy space $\Ha$
(see \eqref{eq:form0}), by $(\cdot,\cdot)_2$ the inner product of $L^2(\RN)$, and by $\Har$ the
subspace of radial functions in $\Ha$.
Hereafter, $2_*\coloneqq +\infty$ if $N=2$ and $2_*\coloneqq 3$ if $N=3$; by \cref{le:green}\,(\ref{green-Ls}),
$\cg_\lambda\in L^s(\RN)$ if and only if $1\le s<2_*$. We first impose the following growth
conditions.
\begin{enumerate}[label=(f\arabic{*}),ref=f\arabic{*}]
    \item \label{cont} $f\colon\C\to\C$ is continuous, $f(\R)\subset\R$, and
    $f(e^{\ii\theta}r)=e^{\ii\theta}f(r)$ for every $r\ge0$ and every $\theta\in\R$.
    \item \label{zero} $\displaystyle\lim_{z\to0}\frac{f(z)}{z}=0$.
    \item \label{infty} There exists $p\in(2,2_*)$ such that
    $\displaystyle\lim_{|z|\to+\infty}\frac{f(z)}{|z|^{p-1}}=0$.
\end{enumerate}
Under (\ref{cont})--(\ref{infty}), the integral $\irn f(u)\overline v\,\dx$ is well defined for all
$u,v\in\Ha$; see \cref{subsec:weak}. We say that $u\in\Ha$ is a \emph{weak solution} of \eqref{eq}
if
\begin{equation}\label{eq:weak}
\lr{-\Delta_\alpha u,v}+\omega(u,v)_2=\irn f(u)\overline v\,\dx
\qquad\text{for every }v\in\Ha,
\end{equation}
whereas $u$ is a \emph{solution} of \eqref{eq} if $u\in\Da$ and \eqref{eq} holds in $L^2(\RN)$.
Every solution is a weak solution, and a weak solution is a solution as soon as
$f(u)\in L^2(\RN)$; see \cref{le:strong,co:strong}.

Let
\begin{equation*}
F(z)\coloneqq \int_0^{|z|}f(s)\,\mathrm{d}s,\qquad z\in\C,
\end{equation*}
and consider the \emph{energy functional}
\begin{equation}\label{def:Jindef}
J(u)\coloneqq \frac12\lr{-\Delta_\alpha u,u}+\frac\omega2\|u\|_2^2-\irn F(u)\,\dx,\qquad u\in\Ha.
\end{equation}
Under (\ref{cont})--(\ref{infty}), $J$ is of class $\mathcal C^1$ and its critical points are
precisely the weak solutions of \eqref{eq}; see \cref{le:C1}.

Under this initial set of assumptions, we have our first main results, i.e., nonexistence of nontrivial weak solutions of \eqref{eq}
that are nonnegative up to a constant phase, cf.
\cite[Proposition~3.13]{BNS}, and two important properties of radial weak solutions.

\begin{theorem}\label{th:nopositive}
Let $N=2$ and $\alpha\in\R$, or let $N=3$ and $\alpha<0$, and let $\omega\in(0,\omega_\alpha]$.
Assume that \textup{(\ref{cont})--(\ref{infty})} hold, and that $f\ge0$ and $f\not\equiv0$ on
$[0,+\infty)$. If $u\in\Ha$ is a weak solution of \eqref{eq} such that $u=e^{\ii\theta}|u|$
a.e. in $\RN$ for some $\theta\in\R$, then $u=0$.
\end{theorem}

\begin{proposition}\label{pr:q-no-tr}
Assume \textup{(\ref{cont})--(\ref{infty})} and let $\omega\in\R$. If $u\in\Har$ is a nontrivial
weak solution of \eqref{eq}, then $q(u)\ne0$; in particular, $u\notin H^1(\RN)$.
\end{proposition}

\begin{proposition}\label{pr:real}
Assume \textup{(\ref{cont})--(\ref{infty})} and let $\omega\in\R$. If $u\in\Har$ is a weak
solution of \eqref{eq}, then there exists $\theta\in\R$ such that $e^{-\ii\theta}u$ is
real-valued.
\end{proposition}

\cref{pr:q-no-tr} was known only for a pure power nonlinearity (see \cite[Lemma 3.8]{BNS}). However, the proof therein does not work solely under \textup{(\ref{cont})--(\ref{infty})}.

The assumptions above alone are not
sufficient to handle the indefinite case, and we add the following conditions on $F$.
\begin{enumerate}[label=(f\arabic{*}),ref=f\arabic{*}]
\setcounter{enumi}{3}
\item \label{Fpos} There exists $z_0\ne0$ such that $F(z_0)>0$.
\item \label{convexF} $F$ is convex on $\C$. 
\item \label{ARF} There exists $\widetilde\gamma>2$ such that
\begin{equation*}
\widetilde\gamma F(z)\le f(z)\overline z\qquad\text{for every }z\in\C.
\end{equation*}
\end{enumerate}

Our first existence result reads as follows; the minimax level $c_\M$ is defined in \eqref{eq:cM}.

\begin{theorem}\label{th:indef}
Let $N=2$ and $\alpha\in\R$, or let $N=3$ and $\alpha<0$. Assume that
$\omega\in(0,\omega_\alpha]$ and that \textup{(\ref{cont})--(\ref{ARF})} are satisfied. Then the following
assertions hold.
\begin{enumerate}[label=(\alph{*}),ref=\alph{*}]
\item\label{th:indef-mult} Equation \eqref{eq} has a sequence
$(u_k)_{k\ge1}\subset\Har$ of radial weak solutions such that
\[
0<c_\M=J(u_1)<J(u_2)<\cdots,\qquad J(u_k)\longrightarrow+\infty .
\]
\item\label{th:indef-le} There exists a radial weak solution
$u_0\in\Har\setminus\{0\}$ of \eqref{eq} such that
\begin{equation*}
0<J(u_0)=\min\bigl\{J(u): u\in\Har\setminus\{0\}\text{ is a weak solution of \eqref{eq}}\bigr\} .
\end{equation*}
\item\label{th:indef1} If $N=2$, or if $N=3$ and the exponent $p$ in
\textup{(\ref{infty})} satisfies $p<5/2$, then $u_k\in\Da$ and \eqref{eq} holds in $L^2(\RN)$ for
every $k\ge0$.
\item\label{th:indef2} For every $k\ge0$ we have $q(u_k)\ne0$; in
particular, $u_k\notin H^1(\RN)$.
\end{enumerate}
\end{theorem}

The Ambrosetti--Rabinowitz condition (\ref{ARF}) can be replaced by a monotonicity-type assumption
together with a weaker growth condition, and in this case the first solution has the least energy
among all nontrivial radial weak solutions.
\begin{enumerate}[label=(f\arabic{*}),ref=f\arabic{*}]
\setcounter{enumi}{6}
\item \label{str_mon} The map
$$
(0,+\infty) \ni t \mapsto \frac{f(t)}{t} \in \R
$$
is nondecreasing.
\item \label{wAR} There holds
\begin{equation*}
\lim_{|z|\to+\infty}\frac{F(z)}{|z|^2}=+\infty.
\end{equation*}
\end{enumerate}

\begin{theorem}\label{th:le}
Let $N=2$ and $\alpha\in\R$, or let $N=3$ and $\alpha<0$. Assume that
$\omega\in(0,\omega_\alpha]$ and that \textup{(\ref{cont})--(\ref{infty})}, \textup{(\ref{str_mon})}, and \textup{(\ref{wAR})} hold. Then equation
\eqref{eq} has a sequence $(u_k)_{k\ge1}\subset\Har$ of radial weak solutions such that
\begin{equation*}
0<c_\M=\inf_{\Ne}J=J(u_1)<J(u_2)<\cdots,\qquad J(u_k)\longrightarrow+\infty,
\end{equation*}
where $\Ne$ is the Nehari--Pankov set defined in \eqref{eq:N}. In particular, $u_1$ is a radial
weak solution of least energy, i.e.,
\begin{equation*}
J(u_1)=\min\bigl\{J(u): u\in\Har\setminus\{0\}\text{ is a weak solution of \eqref{eq}}\bigr\}.
\end{equation*}
Moreover, assertions \textup{(\ref{th:indef1})} and \textup{(\ref{th:indef2})} of \cref{th:indef}
hold for every $k\ge1$.
\end{theorem}

As a consequence of \cref{th:nopositive}, the least-energy solutions found in \cref{th:indef,th:le} are {\em sign-changing},
in sharp contrast with the regime $\omega>\omega_\alpha$.
The number $\omega_\alpha$ is a threshold for
\eqref{eq}. If $\omega>\omega_\alpha$, then the
quadratic form of $-\Delta_\alpha+\omega$ is positive definite on $\Ha$.
For a power nonlinearity $f(u)=|u|^{p-2}u$ with $p>2$ and, in dimension three, $p<3$, the energy
has the mountain pass geometry. In this regime, \eqref{eq} with a focusing nonlinearity
has been widely studied in recent years. For a pure power, ground states were obtained in
\cite{ABCT2,ABCT3,FGI}; they are singular at the origin and positive up to a phase. The stability
of the corresponding standing waves was studied in \cite{FGI} for $N=2$; see also \cite{Fuk} for
uniqueness and nondegeneracy in the plane. General nonlinearities in the spirit of Berestycki and
Lions \cite{BL} were considered in \cite{PW3,PW4}, and a system of coupled equations in \cite{OP}.
In \cite{BNS}, a precise correspondence between \eqref{eq} with a power nonlinearity and
semilinear elliptic equations with an isolated singularity at the origin was established and used
to produce infinitely many singular solutions. As for the evolution problem \eqref{eq:NLS}, we
refer to \cite{CFN1,CFN2,DZ,FN,GMS} and to the references therein; see also the survey \cite{Ten}
for related models. In dimension $N=1$, where the delta interaction is a form-bounded
perturbation of the Laplacian, the existence and the stability of standing waves have been extensively
investigated; see \cite{BC,FJ,FOO,KO} and the references therein.

The picture changes if $0<\omega\le\omega_\alpha$, which is possible only if $N=2$, or $N=3$ and
$\alpha<0$. The spectrum of $-\Delta_\alpha+\omega$ consists
of the simple eigenvalue $\omega-\omega_\alpha\le0$ and of the half-line $[\omega,+\infty)$: zero
lies in a spectral gap if $\omega<\omega_\alpha$, and it is an eigenvalue if
$\omega=\omega_\alpha$. On the one hand, for focusing
powers, Adami et al.~\cite{ABCT2,ABCT3} showed that the energy has no minimizer on the usual
Nehari manifold: its infimum there is zero and is not attained. On the other hand, positive
solutions disappear: if $f\ge0$ and $f\not\equiv0$ on $[0,+\infty)$, then
\eqref{eq} has no nontrivial weak solution which is nonnegative up to a phase; see
\cref{th:nopositive}. For the power nonlinearity in the plane, this was observed in \cite{BNS}.
Moreover, the multiplicity result for focusing powers in \cite[Theorem~2.6]{BNS} requires
$\omega>\omega_\alpha$. For the defocusing power, the existence of positive
standing waves for $0<\omega<\omega_\alpha$ is proved in \cite{FOR}, where the case $\omega=0$ is also
treated in a larger energy space; see also \cite{IR}.

\begin{remark}\label{rem:ass}
(a) By (\ref{cont}), $F(z)=F(|z|)$ and $f(z)\overline z=f(|z|)|z|\in\R$ for every $z\in\C$.
Condition (\ref{convexF}) is a monotonicity condition on $f$: $F$ is convex on $\C$ if and only if $f$ is nondecreasing  on
$[0,+\infty)$. In particular, (\ref{convexF}) implies $F\ge0$.

(b) Condition (\ref{ARF}) is the Ambrosetti--Rabinowitz condition. Together with (\ref{cont}) and
(\ref{Fpos}), it implies the superquadratic growth (\ref{wAR}). Clearly, (\ref{wAR}) implies (\ref{Fpos}).

(c) If (\ref{cont}), (\ref{zero}), and (\ref{str_mon}) hold, then (\ref{convexF}) is satisfied and
$2F(z)\le f(z)\overline z$ for every $z\in\C$. 

(d) For $f(z)=z\log(1+|z|)$, the ratio $f(t)/t=\log(1+t)$ is
strictly increasing, (\ref{infty}) holds for every $p\in(2,2_*)$, and $F(t)\sim\tfrac12 t^2\log t$
as $t\to+\infty$; thus, \cref{th:le} applies, while $tf(t)/F(t)\to2$ excludes (\ref{ARF}). Both
theorems apply to sums of powers $f(z)=\sum_{i=1}^m a_i|z|^{p_i-2}z$ with $a_i>0$ and
$2<p_i<2_*$; for these, one may take any $p\in(\max_i p_i,2_*)$ in (\ref{infty}) and
$\widetilde\gamma=\min_i p_i$ in (\ref{ARF}).
\end{remark}

\begin{remark}\label{rem:real}
For the real-valued problem, it suffices to impose the above assumptions on $\R$, with $f$ odd and
$F(t)=\int_0^tf(s)\,\mathrm{d}s$. The proofs then apply to the functional $J$ restricted to the
real-valued radial functions in the energy space. For the complex problem, in view of \cref{pr:real}, each nonzero radial
weak solution $u$ can itself be made real-valued by a constant phase rotation, which preserves
$J(u)$.
\end{remark}

\begin{remark}\label{rem:qual}
In dimension three, the condition $p<5/2$ in \cref{th:indef}\,(\ref{th:indef1}) guarantees
that $f(u)\in L^2(\R^3)$. For $5/2\le p<3$, we cannot expect the same outcome. For example, if $f(z)=|z|^{r-2}z$ with $5/2\le r<3$, then no weak solution
with $q(u)\ne0$ belongs to $\Da$. The same
obstruction occurs at the borderline $p=5/2$ for $f(z)=|z|^{1/2}z/\sqrt{1+\log(1+|z|)}$, which
satisfies (\ref{infty}) with $p=5/2$. See also \cite[Remark 1.2]{PW3}.
\end{remark}

The proofs of \cref{th:indef,th:le} rely on the critical point theory for indefinite functionals
developed in \cite{BM2017JFA,MSSz}, which is related to the Nehari--Pankov manifold approach of
\cite{Pankov,SW}. Let $X\coloneqq \Har$ and let $X=X^+\oplus\widetilde X$ be the decomposition induced by
the eigenspace $\widetilde X=\C\,\cg_{\omega_\alpha}$; the quadratic part of $J$ is positive
definite on $X^+$ and nonpositive on $\widetilde X$. The convexity assumption (\ref{convexF})
allows us to reduce $J$ to a functional $\widetilde J=J\circ m$ defined on $X^+$, where $m(u)$ is
the unique maximizer of $J$ on the fibre $u+\widetilde X$. The reduced functional has the mountain
pass geometry and inherits the symmetry of $J$, while compactness is provided by the radial symmetry.

Under (\ref{ARF}), the Palais--Smale condition holds, and the multiplicity follows from a symmetric
mountain pass argument in the spirit of \cite{Rab}; see \cref{th:abstract}\,(\ref{abs-mult}).
Under (\ref{str_mon})--(\ref{wAR}), we work with Cerami sequences and with the fountain theorem
\cite{Bartsch,Liu2010}, and the first critical level is characterized as the infimum of $J$
over the Nehari--Pankov set.

The paper is organized as follows. In \cref{sec:prel}, we recall the definition of
$-\Delta_\alpha$ and of the energy space, we collect the properties of the Green's function, we
discuss the relation between weak solutions and solutions, and we prove \cref{pr:q-no-tr,pr:real}. \Cref{sec:indef} is
devoted to the indefinite case: it contains the proofs of \cref{th:nopositive,th:indef,th:le}.

Throughout the paper, $\|\cdot\|_s$ denotes the norm of $L^s(\RN)$, and
$(u,v)_2=\irn u\overline v\,\dx$. All function spaces consist of complex-valued functions. We
regard the energy spaces as real Hilbert spaces when differentiating real-valued functionals; for
instance, the derivative of $u\mapsto\frac12\|u\|_2^2$ at $u$ is $v\mapsto\re(u,v)_2$. The
subscript ``rad'' denotes subspaces of radially symmetric functions. We write $C$ for positive
constants which may change from line to line.

\section{Preliminaries}\label{sec:prel}

In this section, $N\in\{2,3\}$ and $\alpha\in\R$ are arbitrary.

\subsection{The Green's function and the point-interaction Laplacian}\label{subsec:operator}

For $\lambda>0$, the Green's function of $-\Delta+\lambda$ on $\RN$ is
\begin{equation}\label{eq:green}
\cg_\lambda(x)=
\begin{cases}
\dfrac{e^{-\sqrt{\lambda}|x|}}{4\pi|x|} & (N=3),\\[3mm]
\dfrac{1}{2\pi}K_0\bigl(\sqrt{\lambda}|x|\bigr) & (N=2),
\end{cases}
\end{equation}
where $K_0$ is the modified Bessel function of the second kind of order $0$. We also set
\begin{equation}\label{xi}
\xi_\lambda\coloneqq 
\begin{cases}
\dfrac{\sqrt{\lambda}}{4\pi} & (N=3),\\[3mm]
\dfrac{\log\bigl(\frac{\sqrt{\lambda}}{2}\bigr)+\gamma}{2\pi} & (N=2),
\end{cases}
\end{equation}
where $\gamma$ is the Euler--Mascheroni constant. We collect the
properties of $\cg_\lambda$ that are used in the sequel; they follow from \eqref{eq:green}, from the
expansions of $K_0$ and $K_0'$ at the origin, and from the Fourier representation
$\widehat{\cg_\lambda}(k)=(2\pi)^{-N/2}(|k|^2+\lambda)^{-1}$. See also \cite[Proposition 2.1]{PW3}
and \cite{AGHH2}.

\begin{lemma}\label{le:green}
Let $\lambda,\mu>0$.
\begin{enumerate}[label=(\roman{*}),ref=\roman{*}]
\item\label{green-pos} $\cg_\lambda$ is positive, radially symmetric and radially decreasing; it
is smooth in $\RN\setminus\{0\}$ and it decays exponentially at infinity together with its
derivatives. Moreover, as $x\to0$,
\[
\cg_\lambda(x)=
\begin{cases}
\dfrac{1}{4\pi|x|}-\xi_\lambda+o(1) & (N=3),\\[3mm]
-\dfrac{1}{2\pi}\log|x|-\xi_\lambda+o(1) & (N=2).
\end{cases}
\]
\item\label{green-Ls} $\cg_\lambda\in L^s(\RN)$ if and only if $1\le s<2_*$, and
$\cg_\lambda\notin H^1(\RN)$.
\item\label{green-diff} $\cg_\lambda-\cg_\mu\in H^2(\RN)$.
\item\label{green-delta} $\displaystyle\irn(-\Delta\phi+\lambda\phi)\,\cg_\lambda\,\dx=\phi(0)$
for every $\phi\in H^2(\RN)$.
\end{enumerate}
\end{lemma}

Note that $H^2(\RN)\subset\mathcal C(\RN)\cap L^\infty(\RN)$ because $N\le3$, so that the value
$\phi(0)$ in (\ref{green-delta}), as well as in the definition of $\Da$ below, is meaningful.

A rigorous definition of $-\Delta_\alpha$ is obtained through the theory of self-adjoint extensions
of the symmetric operator $-\Delta|_{\mathcal C_0^{\infty}(\RN\setminus\{0\})}$ in $L^2(\RN)$. If
$N\in\{2,3\}$, there exists a one-parameter family $\{-\Delta_\alpha\}_{\alpha\in\R}$ of
self-adjoint operators which realize all nontrivial self-adjoint point perturbations of $-\Delta$; see
\cite{AGH,AGHH1,AGHH2,AH}. In terms of $\cg_\lambda$ and $\xi_\lambda$, they are given by
\begin{align*}
\Da\coloneqq \bigl\{u\in L^2(\RN):{}&\text{there exist } q=q(u)\in\C \text{ and }\lambda>0\text{ such that}\\
&\phi_\lambda\coloneqq u-q(u)\cg_\lambda\in H^2(\RN)\ \text{ and }\ \phi_\lambda(0)=(\alpha+\xi_\lambda)q(u)\bigr\}
\end{align*}
and
\begin{equation*}
-\Delta_\alpha u\coloneqq -\Delta\phi_\lambda-\lambda q(u)\cg_\lambda\qquad\text{for every }u\in\Da.
\end{equation*}
Thus each $u\in\Da$ consists of a \emph{regular part} $\phi_\lambda$
and a \emph{singular part} $q(u)\cg_\lambda$. The number $q(u)$ is called the
\emph{charge} of $u$. The parameter $\lambda$ is free: neither the operator nor the charge depends
on it \cite[Remark 2.1]{ABCT2}. We also recall that $-\Delta|_{\mathcal C_0^{\infty}(\RN\setminus\{0\})}$ is
essentially self-adjoint for $N\ge4$ (see \cite[Theorem X.11]{RS} and \cite{AGHH2}) and that $\cg_\lambda\in L^2(\RN)$ only if $N\le3$, so that
point interactions make sense only in dimensions $N\le3$. 

\subsection{The energy space}\label{subsec:energy}

The natural setting for a variational approach is the
\emph{energy space}
\begin{align*}
\Ha\coloneqq \bigl\{u\in L^2(\RN):{}&\text{there exist } q=q(u)\in\C\text{ and }\lambda>0\text{ such that}\\
&\phi_\lambda\coloneqq u-q(u)\cg_\lambda\in H^1(\RN)\bigr\}.
\end{align*}
In this larger space as well, the charge $q(u)$ is uniquely determined by $u$ and does not depend on
$\lambda$ \cite[Lemma 2.3]{PW3}. By
\cref{le:green}\,(\ref{green-diff}), the space $\Ha$ does not depend on the choice of $\lambda$
either, and the regular parts corresponding to two parameters $\lambda,\mu>0$ are related by
\begin{equation}\label{eq:phi-change}
\phi_\mu=\phi_\lambda+q(u)\,(\cg_\lambda-\cg_\mu).
\end{equation}
For $u=\phi_\lambda+q(u)\cg_\lambda$ and $v=\eta_\lambda+q(v)\cg_\lambda$ in $\Ha$ and for $\lambda>0$,
we set
\begin{equation}\label{eq:form}
\lr{(-\Delta_\alpha+\lambda)u,v}\coloneqq (\nabla\phi_\lambda,\nabla\eta_\lambda)_2
+\lambda(\phi_\lambda,\eta_\lambda)_2+(\alpha+\xi_\lambda)\,q(u)\overline{q(v)},
\end{equation}
where $(u,v)_2\coloneqq \irn u\overline v\,\dx$ is the inner product of $L^2(\RN)$, and
\begin{equation}\label{eq:form0}
\lr{-\Delta_\alpha u,v}\coloneqq \lr{(-\Delta_\alpha+\lambda)u,v}-\lambda(u,v)_2.
\end{equation}
The sesquilinear form \eqref{eq:form0} does not depend on $\lambda$, and it coincides with
$(-\Delta_\alpha u,v)_2$ if $u\in\Da$. In particular,
\[
\lr{-\Delta_\alpha u,u}=\|\nabla\phi_\lambda\|_2^2+\lambda\bigl(\|\phi_\lambda\|_2^2-\|u\|_2^2\bigr)
+(\alpha+\xi_\lambda)|q(u)|^2 .
\]
For every $\lambda>\omega_\alpha$,
\begin{equation}\label{norm}
\|u\|_{\Hal}^2\coloneqq \lr{(-\Delta_\alpha+\lambda)u,u}
=\|\nabla\phi_\lambda\|_2^2+\lambda\|\phi_\lambda\|_2^2+(\alpha+\xi_\lambda)|q(u)|^2
\end{equation}
defines a norm on $\Ha$, and the norms corresponding to different values of $\lambda>\omega_\alpha$
are equivalent; see \cite{FGI,PW3} for details.

The next lemma summarizes the properties of $\Ha$ and of the forms \eqref{eq:form},
\eqref{eq:form0} that we need; we refer to
\cite{ABCT2,ABCT3,FGI,PW3} for the proofs and for more details. 

\begin{lemma}\label{le:space}
The following properties hold.
\begin{enumerate}[label=(\roman{*}),ref=\roman{*}]
\item\label{space-charge} The map $q\colon\Ha\to\C$ is well defined and linear.
\item\label{space-norm} For every $\lambda>\omega_\alpha$, $\|\cdot\|_{\Hal}$ is a norm on $\Ha$,
induced by the real inner product $\re\lr{(-\Delta_\alpha+\lambda)u,v}$, and $\Ha$ is a Hilbert
space; the norms corresponding to different values of $\lambda>\omega_\alpha$ are equivalent. The
maps $u\mapsto q(u)\in\C$ and $u\mapsto\phi_\lambda\in H^1(\RN)$ are linear and continuous, and
$H^1(\RN)=\{u\in\Ha:q(u)=0\}$ is a closed subspace of $\Ha$.
\item\label{space-form} The sesquilinear form $\lr{-\Delta_\alpha u,v}$ defined in
\eqref{eq:form0} does not depend on $\lambda>0$, is Hermitian and continuous on $\Ha$, and is
the closed form associated with the self-adjoint operator $-\Delta_\alpha$; in particular,
\begin{equation}\label{eq:form-op}
\lr{-\Delta_\alpha u,v}=(-\Delta_\alpha u,v)_2\qquad\text{for every }u\in\Da\text{ and }v\in\Ha .
\end{equation}
Moreover, $\lr{-\Delta_\alpha u,u}\ge-\omega_\alpha\|u\|_2^2$ for every $u\in\Ha$ and, if
$\omega_\alpha>0$,
\begin{equation}\label{eq:form-pos}
\lr{-\Delta_\alpha u,u}\ge0\qquad\text{for every }u\in\Ha\text{ such that }(u,\cg_{\omega_\alpha})_2=0 .
\end{equation}
\item\label{space-emb} The embedding $\Ha\hookrightarrow L^s(\RN)$ is continuous for every
$s\in[2,2_*)$, and the embedding $\Har\hookrightarrow L^s(\RN)$ is compact for every
$s\in(2,2_*)$.
\end{enumerate}
\end{lemma}


\subsection{Weak solutions and solutions}\label{subsec:weak}

Assume that $f$ satisfies (\ref{cont})--(\ref{infty}). Then for every $\eps>0$ there exists
$C_\eps>0$ such that
\begin{equation}\label{eq:f-growth0}
|f(z)|\le\eps|z|+C_\eps|z|^{p-1},\qquad |F(z)|\le\eps|z|^2+C_\eps|z|^p
\qquad\text{for every }z\in\C .
\end{equation}
Moreover, by (\ref{cont}), $F(z)=F(|z|)$, $F\in\mathcal C^1(\C)$ and, identifying $\C$ with
$\R^2$, the gradient of $F$ at $z$ is $f(z)$, that is,
\begin{equation}\label{eq:gradF}
\frac{\mathrm d}{\mathrm dt}F(z+tw)\Big|_{t=0}=\re\{f(z)\overline w\}\qquad\text{for every }z,w\in\C .
\end{equation}

Arguing as in \cite[Proposition 4.1]{PW3}, we can prove the following property.

\begin{lemma}\label{le:C1}
Assume \textup{(\ref{cont})--(\ref{infty})} and let $\omega\in\R$. The functional $J$ defined in
\eqref{def:Jindef} is of class $\mathcal C^1$ on $\Ha$, and
\[
J'(u)[v]=\re\Bigl\{\lr{-\Delta_\alpha u,v}+\omega(u,v)_2-\irn f(u)\overline v\,\dx\Bigr\}
\qquad\text{for every }u,v\in\Ha .
\]
In particular, $u\in\Ha$ is a critical point of $J$ if and only if it is a weak solution of
\eqref{eq}. Moreover, $J(e^{\ii\theta}u)=J(u)$ for every $\theta\in\R$, $J(u\circ A)=J(u)$ for
every $A\in O(N)$.
\end{lemma}

The next lemma gives the passage from the weak formulation to the equation in $L^2(\RN)$.

\begin{lemma}\label{le:strong}
Let $u\in\Ha$ and $w\in L^2(\RN)$ be such that $\lr{-\Delta_\alpha u,v}=(w,v)_2$ for every
$v\in\Ha$. Then $u\in\Da$ and $-\Delta_\alpha u=w$.
\end{lemma}

\begin{proof}
Fix $\lambda>0$ and write $u=\phi_\lambda+q\,\cg_\lambda$ with $q=q(u)$. Taking
$v=\eta\in H^1(\RN)$ in the assumed identity, by \eqref{eq:form} and \eqref{eq:form0} we obtain
\[
(\nabla\phi_\lambda,\nabla\eta)_2+\lambda(\phi_\lambda,\eta)_2=(w+\lambda u,\eta)_2
\qquad\text{for every }\eta\in H^1(\RN),
\]
that is, $-\Delta\phi_\lambda+\lambda\phi_\lambda=w+\lambda u\in L^2(\RN)$; hence,
$\phi_\lambda\in H^2(\RN)$. Now, taking $v=\cg_\lambda$, whose regular part vanishes and whose
charge is $1$, we get $(\alpha+\xi_\lambda)q-\lambda(u,\cg_\lambda)_2=(w,\cg_\lambda)_2$, and
therefore, by \cref{le:green}\,(\ref{green-delta}),
\[
(\alpha+\xi_\lambda)q=(w+\lambda u,\cg_\lambda)_2
=\irn(-\Delta\phi_\lambda+\lambda\phi_\lambda)\,\cg_\lambda\,\dx=\phi_\lambda(0).
\]
Thus, $u\in\Da$, and
$-\Delta_\alpha u=-\Delta\phi_\lambda-\lambda q\,\cg_\lambda
=w+\lambda u-\lambda\phi_\lambda-\lambda q\,\cg_\lambda=w$.
\end{proof}

\begin{corollary}\label{co:strong}
Assume \textup{(\ref{cont})--(\ref{infty})}, let $\omega\in\R$ and let $u\in\Ha$ be a weak
solution of \eqref{eq}. If $f(u)\in L^2(\RN)$, then $u\in\Da$ and \eqref{eq} holds in $L^2(\RN)$.
This is the case if one of the following conditions is satisfied:
\begin{enumerate}[label=(\roman{*}),ref=\roman{*}]
\item\label{strong-2} $N=2$;
\item\label{strong-3} $N=3$ and $p<5/2$;
\item\label{strong-q} $q(u)=0$.
\end{enumerate}
\end{corollary}

\begin{proof}
The first assertion follows from \cref{le:strong} with $w\coloneqq f(u)-\omega u$. By
\eqref{eq:f-growth0}, $|f(u)|\le C(|u|+|u|^{p-1})$, so that $f(u)\in L^2(\RN)$ as soon as
$u\in L^2(\RN)\cap L^{2(p-1)}(\RN)$. By \cref{le:space}\,(\ref{space-emb}), this holds in case
(\ref{strong-2}) and, since $2(p-1)<3$ if and only if $p<5/2$, in case (\ref{strong-3}). In case
(\ref{strong-q}), we may assume $N=3$; then, $u\in H^1(\R^3)\subset L^s(\R^3)$ for every
$s\in[2,6]$, and $2<2(p-1)<4$ because $p<3$.
\end{proof}

\subsection{Two properties of radial weak solutions}\label{subsec:charge}

We prove \cref{pr:q-no-tr,pr:real}.

\begin{proof}[Proof of \cref{pr:q-no-tr}]
Set $g(z)\coloneqq f(z)-\omega z$ and assume by contradiction that $q(u)=0$, so that
$\phi\coloneqq u\in H^1(\RN)$ is radial.
By \cref{co:strong}, $u\in\Da$ and \eqref{eq} holds in $L^2(\RN)$. Since the
charge of $u$ vanishes, the definition of $\Da$ yields $\phi\in H^2(\RN)$,
$\phi(0)=(\alpha+\xi_\lambda)q(u)=0$ and
\begin{equation*}
-\Delta\phi=g(\phi)\qquad\text{a.e. in }\RN .
\end{equation*}
As $N\le3$, $\phi$ is bounded and continuous; hence $g(\phi)\in L^\infty(\RN)$ and, by elliptic
regularity, $\phi\in W^{2,r}_{\mathrm{loc}}(\RN)$ for every $r<+\infty$. In particular,
$\phi\in\mathcal C^1(\RN)$ and, $\phi$ being radial, $\nabla\phi(0)=0$.\\
We still denote by $\phi$ the radial profile of $\phi$. Note that
$\phi\in\mathcal C^1([0,+\infty))$, $\phi(0)=\phi'(0)=0$, and
\begin{equation*}
-\bigl(r^{N-1}\phi'(r)\bigr)'=r^{N-1}g\bigl(\phi(r)\bigr)\qquad\text{for }r\in(0,+\infty).
\end{equation*}
Let $a\ge0$ be such that $\phi(a)=\phi'(a)=0$. At $a=0$, the flux $r^{N-1}\phi'(r)$ tends to zero as $r\to0$,
and $t^{1-N}\int_0^t s^{N-1}g(\phi(s))\,\mathrm ds=O(t)$ because $g(\phi)$ is bounded.
Integrating twice from $a$ therefore gives
\begin{equation}\label{eq:est-phi}
\phi(r)=-\int_a^r t^{1-N}\int_a^t s^{N-1}g\bigl(\phi(s)\bigr)\,\mathrm ds\,\mathrm dt
\qquad\text{for every }r\ge a .
\end{equation}
Since $\phi$ is bounded, $g$ is continuous and $g(z)/z\to-\omega$ as $z\to0$ by (\ref{zero}),
there exists $L>0$ such that
\begin{equation*}
\bigl|g\bigl(\phi(s)\bigr)\bigr|\le L|\phi(s)|\qquad\text{for every }s\ge0 .
\end{equation*}
Fix $h>0$ such that $Lh^2<2$. Let $a\ge0$ be as before and set
$M_a\coloneqq \sup_{[a,a+h]}|\phi|$. Since $(s/t)^{N-1}\le1$ for $a\le s\le t$, from \eqref{eq:est-phi}
we get, for every $r\in[a,a+h]$,
\begin{equation*}
|\phi(r)|\le L M_a\int_a^r(t-a)\,\mathrm dt\le\frac{Lh^2}{2}\,M_a .
\end{equation*}
Taking the supremum over $r\in[a,a+h]$, we obtain $M_a\le\frac{Lh^2}{2}M_a$, whence $M_a=0$. Thus,
$\phi\equiv0$ on $[a,a+h]$ and, in particular, $\phi(a+h)=\phi'(a+h)=0$. Starting from $a=0$ and
iterating, we conclude that $\phi\equiv0$ on $[0,+\infty)$, which contradicts the nontriviality of
$u$.
\end{proof}

\begin{proof}[Proof of \cref{pr:real}]
Let $U$ be the radial profile of $u$,
and put $h(t)\coloneqq f(t)/t$ for $t>0$ and $h(0)\coloneqq 0$. Then, $h$ is real-valued and continuous by
(\ref{cont})--(\ref{zero}), and $f(z)=h(|z|)z$ for every $z\in\C$.
On each compact subinterval of $(0,+\infty)$, the profile $U$ belongs to $H^1$ and is therefore continuous.
Let $v\in\mathcal C_c^\infty(\RN\setminus\{0\})$. Then, $v\in H^1(\RN)$, so that $q(v)=0$, and
$-\Delta\cg_\lambda+\lambda\cg_\lambda=0$ in a neighbourhood of the support of $v$. Hence,
\eqref{eq:form} and \eqref{eq:form0} give
\[
\lr{-\Delta_\alpha u,v}=(\nabla\phi_\lambda,\nabla v)_2-\lambda q(u)(\cg_\lambda,v)_2
=\irn\nabla u\cdot\nabla\overline v\,\dx .
\]
Therefore, testing \eqref{eq:weak} away from the origin gives
\[
(r^{N-1}U')'=r^{N-1}\bigl(\omega-h(|U|)\bigr)U\qquad\text{in }(0,+\infty).
\]
Thus, $U$ is of class $\mathcal C^2$ there, and $r^{N-1}\im(\overline U U')$ is constant. Indeed, set $c(r)\coloneqq \omega-h(|U(r)|)$ for $r>0$; then, $c$ is real-valued and continuous on
$(0,+\infty)$, and $U$ solves the linear equation
\begin{equation}\label{eq:lin}
(r^{N-1}y')'=r^{N-1}c(r)\,y\qquad\text{in }(0,+\infty).
\end{equation}
Since $c$ is real,
\[
\frac{\mathrm d}{\mathrm dr}\bigl(r^{N-1}\,\overline U\,U'\bigr)
=r^{N-1}|U'|^2+\overline U\,\bigl(r^{N-1}U'\bigr)'
=r^{N-1}\bigl(|U'|^2+c\,|U|^2\bigr)\in\R ,
\]
so that $r^{N-1}\im(\overline U U')$ is constant. Its absolute value
is integrable on $(1,+\infty)$ by the Cauchy--Schwarz inequality, since $u=\phi_\lambda+q(u)\cg_\lambda$
belongs to $H^1(\{|x|>1\})$. The constant is therefore zero. Since $c$ is real, $\re U$ and $\im U$ are real solutions of \eqref{eq:lin} on $(0,+\infty)$, and their
Wronskian $\re U\,(\im U)'-\im U\,(\re U)'=\im(\overline U U')$ vanishes. Uniqueness for the linear
initial value problem then gives their linear dependence over $\R$; that is, $U$ takes values in a
line $e^{\ii\theta}\R$ with $\theta\in\R$, which is the claim.
\end{proof}

\section{Proofs of the main theorems}\label{sec:indef}

Throughout this section, we assume that $N=2$ and $\alpha\in\R$, or that $N=3$ and $\alpha<0$, and
we fix $\omega\in(0,\omega_\alpha]$. We work in the radial space
\[
X\coloneqq \Har ,
\]
endowed with one of the equivalent norms \eqref{norm}. By \cref{le:space}\,(\ref{space-emb}),
\begin{equation}\label{eq:radial-compact}
X\hookrightarrow L^s(\RN)\quad\text{compactly for every }s\in(2,2_*).
\end{equation}
By
\cref{le:C1}, the critical points of $J\colon X\to\R$ are precisely the radial weak solutions of
\eqref{eq}.

\begin{lemma}\label{le:ass}
Assume \textup{(\ref{cont})} and \textup{(\ref{zero})}.
\begin{enumerate}[label=(\roman{*}),ref=\roman{*}]
\item\label{ass-conv} $F$ is convex 
on $\C$ if and only if $f$ is
nondecreasing 
on $[0,+\infty)$. If $F$ is convex, then
$f\ge0$ on $[0,+\infty)$, $F\ge0$ on $\C$, and
\begin{equation}\label{eq:convexity}
F(z)\ge F(w)+\re\bigl\{f(w)\overline{(z-w)}\bigr\}\qquad\text{for every }z,w\in\C .
\end{equation}
\item\label{ass-AR} If \textup{(\ref{Fpos})} and \textup{(\ref{ARF})} hold, then
\textup{(\ref{wAR})} holds.
\item\label{ass-mon} If \textup{(\ref{str_mon})} holds, then $2F(z)\le f(z)\overline z$ for every
$z\in\C$.
\end{enumerate}
\end{lemma}

\begin{proof}
By (\ref{cont}) and (\ref{zero}), we can write $F(z)=\Phi(|z|)$, where
$\Phi(t)\coloneqq \int_0^tf(s)\,\mathrm ds$ is of class $\mathcal C^1$ on $[0,+\infty)$, $\Phi'=f$ and
$f(0)=0$.

(\ref{ass-conv}) If $F$ is convex, then so is its restriction to the real axis; hence $\Phi$ is
convex on $[0,+\infty)$ and $f=\Phi'$ is nondecreasing there. Consequently, $f\ge f(0)=0$ on
$[0,+\infty)$, and $F\ge0$. Conversely, if $f$ is nondecreasing on $[0,+\infty)$, then $\Phi$ is
convex and nondecreasing, and for $z,w\in\C$ and $\tau\in[0,1]$ we have
\[
F\bigl(\tau z+(1-\tau)w\bigr)=\Phi\bigl(|\tau z+(1-\tau)w|\bigr)
\le\Phi\bigl(\tau|z|+(1-\tau)|w|\bigr)\le\tau F(z)+(1-\tau)F(w).
\]
Finally, \eqref{eq:convexity} is the gradient inequality for the convex function
$F\in\mathcal C^1(\C)$; see \eqref{eq:gradF}.

(\ref{ass-AR}) By (\ref{ARF}), for $t>0$,
\[
\frac{\mathrm d}{\mathrm dt}\left(\frac{\Phi(t)}{t^{\widetilde\gamma}}\right)
=\frac{tf(t)-\widetilde\gamma\,\Phi(t)}{t^{\widetilde\gamma+1}}\ge0 .
\]
Hence, $\Phi(t)\ge\Phi(t_0)\,(t/t_0)^{\widetilde\gamma}$ for $t\ge t_0\coloneqq |z_0|$, where
$\Phi(t_0)=F(z_0)>0$ by (\ref{Fpos}). Since $\widetilde\gamma>2$ and $F(z)=\Phi(|z|)$, we obtain
(\ref{wAR}).

(\ref{ass-mon}) Let $\kappa(t)\coloneqq f(t)/t$ for $t>0$. By (\ref{zero}), $\kappa(t)\to0$ as $t\to0^+$;
since $\kappa$ is nondecreasing, $\kappa\geq 0$ and $f(t)=t\kappa(t)$ is nonnegative and nondecreasing on $(0,+\infty)$. Then,
\[
F(t) = \int_0^t f(s) \,\mathrm ds = \int_0^t \kappa(s) s \,\mathrm ds \leq \kappa(t) \int_0^t  s \,\mathrm ds = \frac12 f(t)t.
\]
Finally, $2 F(z) \leq f(z) \overline{z}$ for all $z \in \C$ thanks to the gauge invariance in \textup{(\ref{cont})}.
\end{proof}

\begin{lemma}\label{le:str_conv}
Assume \textup{(\ref{cont})}--\textup{(\ref{infty})}, \textup{(\ref{convexF})}, and \textup{(\ref{wAR})}. The map
$$
\C \ni s \mapsto \int_{\R^N} F(u+s \cg_{\omega_\alpha})\,\dx \in \R
$$
is strictly convex for every $u \in X$.
\end{lemma}

\begin{proof}
Fix $u\in X$ and set
\[
 \Phi(s)\coloneqq \int_{\R^N}F(u+s \cg_{\omega_\alpha} )\,\dx,\qquad s\in\C .
\]
Since $F$ is convex, so is $\Phi$. We must show that for all $s_1\neq s_2$
and $\theta\in(0,1)$,
\[
 \Phi\bigl(\theta s_1+(1-\theta)s_2\bigr)<\theta\,\Phi(s_1)+(1-\theta)\,\Phi(s_2).
\]
Suppose, to the contrary, that equality holds for some $s_1\neq s_2$ and
some $\theta\in(0,1)$.

Let $U$ be the radial profile of $u$, i.e., $u(x)=U(|x|)$. Since $u$ is radial
and belongs to $H^1$ on every annulus away from the origin, $U$ has a
continuous representative on $(0,+\infty)$, which we use from now on. For $r>0$
put $z_j(r)=U(r)+s_j\cg_{\omega_\alpha}(r)$, $j=1,2$, and
\[
 g(r)=\theta F(z_1(r))+(1-\theta)F(z_2(r))
 -F\bigl(\theta z_1(r)+(1-\theta)z_2(r)\bigr).
\]
By convexity of $F$ we have $g\ge 0$, and $g$ is continuous on $(0,+\infty)$. Since
$$
\theta z_1+(1-\theta)z_2=U+(\theta s_1+(1-\theta)s_2)\cg_{\omega_\alpha},$$
passing to polar
coordinates turns our assumption into
\[
 \int_0^\infty g(r)\,r^{N-1}\,\dr=0 .
\]
Hence $g(r)=0$ for every $r>0$.

We use the following elementary fact. Let $G\colon\R^2\to\R$ be convex and
differentiable, let $a,b\in\R^2$, $w=\theta a+(1-\theta)b$, and assume
$\theta G(a)+(1-\theta)G(b)=G(w)$. Then $\nabla G(a)=\nabla G(b)$.

Identifying $\C$ with $\R^2$ and applying this with $G=F$, $a=z_1(r)$,
$b=z_2(r)$, we obtain 
\[
 \nabla F(z_1(r))=\nabla F(z_2(r))\qquad(r>0).
\]

Let $c(r) \coloneqq  |\nabla F(z_1(r))| = |\nabla F(z_2(r))|$. By (\ref{cont}),
$\nabla F(z)=f(|z|)\,z/|z|$ for $z\neq 0$, so $c(r)=f(|z_j(r)|)$ whenever
$z_j(r)\neq 0$. By \cref{le:ass}(\ref{ass-conv}), $f$ is nonnegative and nondecreasing on
$[0,+\infty)$, and so $tf(t)\ge F(t)$ for $t>0$; hence, $f(t)\to+\infty$ as
$t\to+\infty$ by (\ref{wAR}). Since $z_1-z_2=(s_1-s_2)\cg_{\omega_\alpha}$, the triangle inequality
gives
\[
 M(r)\coloneqq \max_j |z_j(r)|\ \ge\ \tfrac12\,|s_1-s_2|\,\cg_{\omega_\alpha}(r)\longrightarrow\infty
 \qquad\text{as } r\to 0^+ .
\]
For $r$ small we have $M(r)>0$, so $c(r)=f(M(r))\to+\infty$ as $r\to 0^+$.

Choose $\delta>0$ such that $c(r)>0$ for $0<r<\delta$. For such $r$ both
$z_j(r)$ are nonzero, and by (\ref{cont})
\[
 \frac{z_1(r)}{|z_1(r)|}=\frac{\nabla F(z_1(r))}{c(r)}
 =\frac{\nabla F(z_2(r))}{c(r)}=\frac{z_2(r)}{|z_2(r)|}.
\]
Thus $z_1(r)$ and $z_2(r)$ lie on the same ray from the origin. They are
distinct, since $z_1(r)-z_2(r)=(s_1-s_2)\cg_{\omega_\alpha}(r)\neq 0$, so their moduli are
distinct:
\[
 \alpha(r)\coloneqq \min_j|z_j(r)|<\beta(r)\coloneqq \max_j|z_j(r)| .
\]
As $f(\alpha(r))=f(\beta(r))=c(r)$ and $f$ is nondecreasing, $f$ is constant,
equal to $c(r)$, on the interval $[\alpha(r),\beta(r)]$.

Fix $r_0\in(0,\delta)$ and choose $t$ with $\alpha(r_0)<t<\beta(r_0)$. The
functions $\alpha$ and $\beta$ are continuous, so $\alpha(r)<t<\beta(r)$ for
all $r$ in a neighbourhood of $r_0$, and  $c(r)=f(t)=c(r_0)$ there.
Hence, $c$ is locally constant on $(0,\delta)$ at every $r_0 \in (0,\delta)$. Thus, $c$ is constant on $(0,\delta)$, which contradicts $c(r)\to+\infty$ as $r\to 0^+$.
\end{proof}

\subsection{Nonexistence of solutions of constant sign}\label{subsec:nopositive}

\begin{proof}[Proof of \cref{th:nopositive}]
By (\ref{cont}), $e^{-\ii\theta}u=|u|$ is a weak solution of \eqref{eq}; hence, we may assume
that $u\ge0$. Testing \eqref{eq:weak} with $\cg_{\omega_\alpha}$, we obtain
\[
(\omega-\omega_\alpha)\irn u\,\cg_{\omega_\alpha}\,\dx=\irn f(u)\,\cg_{\omega_\alpha}\,\dx .
\]
Since $\cg_{\omega_\alpha}>0$ and $f\ge0$ on $[0,+\infty)$, the left-hand side is nonpositive, and the
right-hand side is nonnegative; therefore, both vanish. If $\omega<\omega_\alpha$, this gives
$\irn u\,\cg_{\omega_\alpha}\,\dx=0$, whence $u=0$.

Now let $\omega=\omega_\alpha$. Then, $f(u)\cg_{\omega_\alpha}=0$ a.e., i.e., $f(u)=0$ a.e. in $\RN$, and $u$
is a weak solution of $-\Delta_\alpha u+\omega_\alpha u=0$. By \cref{le:strong}, $u\in\Da$ and
$-\Delta_\alpha u=-\omega_\alpha u$. Since the eigenvalue $-\omega_\alpha$ is simple,
$u=\tau\cg_{\omega_\alpha}$ for some $\tau\ge0$. If $\tau>0$, then $f(\tau\cg_{\omega_\alpha})=0$ a.e. in $\RN$; but
$\cg_{\omega_\alpha}$ is continuous in $\RN\setminus\{0\}$ and, by \cref{le:green}\,(\ref{green-pos}),
$\cg_{\omega_\alpha}(\RN\setminus\{0\})=(0,+\infty)$, so that the continuous function $f$ would vanish
identically on $(0,+\infty)$, contrary to the assumption. Hence, $\tau=0$.
\end{proof}

\subsection{The spectral decomposition}\label{subsec:split}

By \cref{le:green}, $\cg_{\omega_\alpha}$ is real-valued, positive and radial; moreover, $\cg_{\omega_\alpha}\in\Da$ and
$-\Delta_\alpha\cg_{\omega_\alpha}=-\omega_\alpha\cg_{\omega_\alpha}$. For $u,v\in X$ we set
\[
Q_\omega(u,v)\coloneqq \lr{-\Delta_\alpha u,v}+\omega(u,v)_2,\qquad Q_\omega(u)\coloneqq Q_\omega(u,u),
\]
so that $Q_\omega$ is the quadratic form of the operator $-\Delta_\alpha+\omega$, whose spectrum
consists of the eigenvalue $\omega-\omega_\alpha\le0$ and the essential spectrum $[\omega,+\infty)$. We consider the
subspaces
\begin{equation}\label{eq:spectral-splitting}
\widetilde X\coloneqq \C\,\cg_{\omega_\alpha},
\qquad
X^+\coloneqq \bigl\{u\in X:(u,\cg_{\omega_\alpha})_2=0\bigr\},
\end{equation}
and for $u\in X$ we write $u=u^++\widetilde u$ with $u^+\in X^+$ and
$\widetilde u=\frac{(u,\cg_{\omega_\alpha})_2}{\|\cg_{\omega_\alpha}\|_2^2}\,\cg_{\omega_\alpha}\in\widetilde X$.

\begin{lemma}\label{le:split}
The following properties hold.
\begin{enumerate}[label=(\roman{*}),ref=\roman{*}]
\item\label{split-orth} $Q_\omega(u^+,\widetilde u)=0$ for every $u^+\in X^+$ and
$\widetilde u\in\widetilde X$; hence, $Q_\omega(u)=Q_\omega(u^+)+Q_\omega(\widetilde u)$ for every
$u\in X$.
\item\label{split-neg} $Q_\omega(s\cg_{\omega_\alpha})=-(\omega_\alpha-\omega)\|\cg_{\omega_\alpha}\|_2^2\,|s|^2\le0$ for every
$s\in\C$.
\item\label{split-pos} For every $u\in X^+$ and every $\lambda>\omega_\alpha$,
\[
\omega\|u\|_2^2\le Q_\omega(u)\le\|u\|_{\Hal}^2\le\frac{\lambda}{\omega}\,Q_\omega(u).
\]
\item\label{split-norm} $X^+$ is an infinite-dimensional Hilbert space with the inner product
$\lr{u,v}\coloneqq \re Q_\omega(u,v)$ and the norm $\|u\|^2\coloneqq Q_\omega(u)$. Moreover,
$X=X^+\oplus\widetilde X$ is a topological direct sum and, writing $\widetilde u=s\cg_{\omega_\alpha}$ and
$|\widetilde u|_*\coloneqq |s|$,
\begin{equation*}
\|u\|_X^2\coloneqq \|u^+\|^2+|\widetilde u|_*^2
\end{equation*}
defines an equivalent norm on $X$.
\end{enumerate}
\end{lemma}

\begin{proof}
(\ref{split-orth}) Since the form $\lr{-\Delta_\alpha\cdot,\cdot}$ is Hermitian, by
\eqref{eq:form-op} we have, for every $u\in X$,
\[
Q_\omega(u,\cg_{\omega_\alpha})=\overline{(-\Delta_\alpha\cg_{\omega_\alpha},u)_2}+\omega(u,\cg_{\omega_\alpha})_2=(\omega-\omega_\alpha)(u,\cg_{\omega_\alpha})_2,
\]
which vanishes if $u\in X^+$. Assertion (\ref{split-neg}) follows from the same identity with $u=\cg_{\omega_\alpha}$.

(\ref{split-pos}) Let $u\in X^+$. By \eqref{eq:form-pos},
$Q_\omega(u)\ge\omega\|u\|_2^2$. Moreover, by \eqref{eq:form0} and \eqref{norm},
$\|u\|_{\Hal}^2=Q_\omega(u)+(\lambda-\omega)\|u\|_2^2$, and the remaining two inequalities follow
because $0<\omega\le\omega_\alpha<\lambda$.

(\ref{split-norm}) The projection $u\mapsto\widetilde u$ is continuous on $X$ because
$X\hookrightarrow L^2(\RN)$; hence, the sum is topological. By (\ref{split-pos}), $\|\cdot\|$ is
equivalent on $X^+$ to the norm of $X$, and on the finite-dimensional space $\widetilde X$ all
norms are equivalent; this gives the equivalence of $\|\cdot\|_X$ with the norm of $X$. Finally, $X^+$
is infinite-dimensional because it has finite codimension in the infinite-dimensional space $X$.
\end{proof}

For $\widetilde u,\widetilde v\in\widetilde X$ we set
\[
a_\omega(\widetilde u,\widetilde v)\coloneqq -Q_\omega(\widetilde u,\widetilde v),
\qquad
a_\omega(\widetilde u)\coloneqq a_\omega(\widetilde u,\widetilde u)
=(\omega_\alpha-\omega)\|\cg_{\omega_\alpha}\|_2^2\,|\widetilde u|_*^2\ge0 .
\]
Thus $a_\omega$ is positive definite on $\widetilde X$ if $0<\omega<\omega_\alpha$, while
$a_{\omega_\alpha}\equiv0$. By \cref{le:split}\,(\ref{split-orth}), the energy functional takes
the form
\begin{equation}\label{eq:J-BM-form}
J(u)=\frac12\|u^+\|^2-I(u),
\qquad
I(u)\coloneqq \frac12a_\omega(\widetilde u)+\irn F(u)\,\dx,
\end{equation}
and, for every $u,v\in X$,
\begin{equation}\label{eq:Jprime-split}
J'(u)[v]=\lr{u^+,v^+}-I'(u)[v],
\qquad
I'(u)[v]=\re\,a_\omega(\widetilde u,\widetilde v)+\re\irn f(u)\overline v\,\dx .
\end{equation}

\subsection{Critical point theory for indefinite functionals}\label{subsec:abstract}

We recall the abstract setting of \cite[Section 4]{BM2017JFA} and \cite[Section 3]{MSSz}. Let $X$
be a reflexive Banach space with a topological direct sum decomposition
$X=X^+\oplus\widetilde X$, where $X^+$ is a nonzero Hilbert space with norm $\|\cdot\|$.
For $u\in X$ we write $u=u^++\widetilde u$ with $u^+\in X^+$ and
$\widetilde u\in\widetilde X$. As in the cited papers, we equip $X$ with the
equivalent direct-sum norm
$\|u\|_X^2=\|u^+\|^2+\|\widetilde u\|_{\widetilde X}^2$, where
$\|\cdot\|_{\widetilde X}$ denotes the norm on $\widetilde X$. Let $\T$ be the
topology on $X$ given by the product of the norm topology of $X^+$ and the weak topology of
$\widetilde X$, so that $u_n\overset{\T}{\longrightarrow}u$ means $u_n^+\to u^+$ and
$\widetilde u_n\weakto\widetilde u$. Let $J\in\mathcal C^1(X,\R)$ be of the form
\[
J(u)=\frac12\|u^+\|^2-I(u),
\]
and set
\begin{equation}\label{eq:M}
\M\coloneqq \bigl\{u\in X:J'(u)[v]=0\text{ for every }v\in\widetilde X\bigr\},
\end{equation}
\begin{equation}\label{eq:N}
\Ne\coloneqq \bigl\{u\in X\setminus\widetilde X:J'(u)[u]=0\text{ and }J'(u)[v]=0\text{ for every }v\in\widetilde X\bigr\}\subset\M .
\end{equation}
Clearly, $\M$ contains all the critical points of $J$. Consider the following conditions.
\begin{enumerate}[label=(A\arabic{*}),ref=A\arabic{*}]
	\item \label{A1} $I\in\mathcal C^1(X,\R)$ and $I(u)\ge I(0)=0$ for every $u\in X$.
	\item \label{A2} $I$ is $\T$-sequentially lower semicontinuous: if
	$u_n\overset{\T}{\longrightarrow}u$, then $\liminf_nI(u_n)\ge I(u)$.
	\item \label{A3} If $u_n\overset{\T}{\longrightarrow}u$ and $I(u_n)\to I(u)$, then $u_n\to u$.
	\item \label{A4} There exists $r>0$ such that
	$a\coloneqq \inf\bigl\{J(u):u\in X^+,\ \|u\|=r\bigr\}>0$.
\end{enumerate}
\begin{enumerate}[label=(B\arabic{*}),ref=B\arabic{*}]
	\item \label{B1} $\|u^+\|+I(u)\to+\infty$ as $\|u\|_X\to+\infty$.
	\item \label{B2} $I(t_nu_n)/t_n^2\to+\infty$ if $t_n\to+\infty$ and $u_n^+\to u^+$ for some
	$u^+\ne0$.
\end{enumerate}
\begin{enumerate}[label=(B\arabic{*}),ref=B\arabic{*}]
\setcounter{enumi}{3}
\item \label{B4} If $u\in\M$, then $I(u)<I(u+v)$ for every $v\in\widetilde X\setminus\{0\}$.
\end{enumerate}
\begin{enumerate}[label=(I\arabic{*}),ref=I\arabic{*}]
	\setcounter{enumi}{7}
	\item \label{I8} For every $u\in\Ne$, $v\in\widetilde X$ and $t\ge0$,
	\begin{equation}\label{eq:I8}
	I(u)-I(tu+v)+I'(u)\Bigl[\frac{t^2-1}{2}\,u+tv\Bigr]\le0 .
	\end{equation}
\end{enumerate}
Conditions (\ref{A1})--(\ref{A4}), (\ref{B1}), (\ref{B2}) and (\ref{B4}) are those of
\cite[Section 4]{BM2017JFA} and correspond to (I1)--(I7) in \cite[Section 3]{MSSz}.
Condition (\ref{I8}) is taken from \cite{MSSz}. Bartsch and Mederski additionally require
$J(u)>0$ in their definition of the Nehari--Pankov set.
If $\widetilde X$ is finite-dimensional, as in our application, then $\T$ is the norm topology, and
(\ref{A2})--(\ref{A3}) are trivially satisfied by every continuous $I$. The following theorem
collects, in this case, the results of \cite{BM2017JFA,MSSz} that we need; the properties of the
map $m$ in (\ref{abs-m}) are established in the proof of \cite[Theorem 4.4]{BM2017JFA} and recalled
in \cite[Section 3]{MSSz}.

\begin{theorem}[{\cite[Theorem 4.4]{BM2017JFA}, \cite[Theorem 3.3]{MSSz}}]\label{th:abstract}
Assume that
\textup{(\ref{A1})--(\ref{A4})}, \textup{(\ref{B1})}, \textup{(\ref{B2})}, and \textup{(\ref{B4})}
hold.
\begin{enumerate}[label=(\alph{*}),ref=\alph{*}]
\item\label{abs-m} For every $u\in X^+$ there exists a unique $m(u)\in\M$ such that
$m(u)^+=u$; $m(u)$ is the unique minimizer of $I$, and hence the unique maximizer of $J$, on
$u+\widetilde X$. The map $m\colon X^+\to\M$ is a homeomorphism, whose inverse is $u\mapsto u^+$.
The functional $\widetilde J\coloneqq J\circ m$ belongs to $\mathcal C^1(X^+,\R)$ and
\[
\widetilde J'(u)=J'\bigl(m(u)\bigr)\big|_{X^+}\qquad\text{for every }u\in X^+ .
\]
In particular, $u\in X^+$ is a critical point of $\widetilde J$ if and only if $m(u)$ is a
critical point of $J$. If $J$ is even, then so is $\widetilde J$.
\item\label{abs-c} Let
\begin{equation}\label{eq:cM}
c_\M\coloneqq \inf_{\gamma\in\Gamma}\,\max_{t\in[0,1]}J\bigl(\gamma(t)\bigr),
\qquad
\Gamma\coloneqq \bigl\{\gamma\in\mathcal C([0,1],\M):\gamma(0)=0,\ \|\gamma(1)^+\|>r,\ J(\gamma(1))<0\bigr\},
\end{equation}
where $r$ and $a$ are given by \textup{(\ref{A4})}. Then, $c_\M\ge a>0$, and there exists a
Palais--Smale sequence for $J$ at the level $c_\M$ which is contained in $\M$.
\item\label{abs-PS} If every Palais--Smale sequence for $J$ at the level $c_\M$ contained in
$\M$ has a convergent subsequence, then $c_\M$ is a critical value of $J$.
\item\label{abs-mult} If $J$ is even, $X^+$ is infinite-dimensional, and for every $c\in\R$ every
Palais--Smale sequence for $J$ at the level $c$ contained in $\M$ has a convergent subsequence,
then $J$ has an unbounded sequence of critical values.
\item\label{abs-I8} If, in addition, \textup{(\ref{I8})} holds, then $c_\M=\inf_{\Ne}J$, and
$\widetilde J$ has a Cerami sequence at the level $c_\M$, i.e., a sequence
$(u_n)_n\subset X^+$ such that $\widetilde J(u_n)\to c_\M$ and
$(1+\|u_n\|)\,\|\widetilde J'(u_n)\|_{(X^+)'}\to0$.
\end{enumerate}
\end{theorem}

\subsection{Verification of the abstract assumptions}\label{subsec:geom}

We return to the functional \eqref{eq:J-BM-form} on $X=\Har$ with the decomposition
\eqref{eq:spectral-splitting} and the norms of \cref{le:split}. The sets $\M$ and $\Ne$ are
defined by \eqref{eq:M} and \eqref{eq:N}.

\begin{lemma}\label{le:geom}
Assume \textup{(\ref{cont})}--\textup{(\ref{infty})}, \textup{(\ref{convexF})}, and \textup{(\ref{wAR})}. The functional $I$ defined in \eqref{eq:J-BM-form} satisfies
\textup{(\ref{A1})--(\ref{A4})}, \textup{(\ref{B1})},
\textup{(\ref{B4})}, and the following stronger version of \textup{(\ref{B2})}: if
$t_n\to+\infty$ and $u_n=u_n^++\widetilde u_n\in X$ are such that $u_n^+\weakto u^+$ in $X^+$
for some $u^+\ne0$, then
\begin{equation}\label{eq:B2}
\frac{I(t_nu_n)}{t_n^2}\longrightarrow+\infty .
\end{equation}
\end{lemma}

\begin{proof}
(\ref{A1}) By \eqref{eq:f-growth0} and the continuous embedding
$X\hookrightarrow L^2(\RN)\cap L^p(\RN)$, the functional $I$ is of class $\mathcal C^1$ (see also
\cref{le:C1}). Moreover, $I(u)\ge I(0)=0$, because $F\ge0$ and $a_\omega\ge0$.

\smallskip
(\ref{A2})--(\ref{A3}) Since $\widetilde X$ is finite-dimensional, $\T$-convergence coincides
with convergence in $X$, and both conditions follow from the continuity of $I$.

\smallskip
(\ref{A4}) Let $K>0$ be such that $\|u\|_2^2\le K\|u\|_X^2$ and $\|u\|_p^p\le K\|u\|_X^p$ for
every $u\in X$. For $u\in X^+$ we have $I(u)=\irn F(u)\,\dx$ and $\|u\|_X=\|u\|$, so that
\eqref{eq:f-growth0} with $\eps=1/(4K)$ yields
\[
J(u)=\frac12\|u\|^2-\irn F(u)\,\dx\ge\frac14\|u\|^2-C\|u\|^p .
\]
Since $p>2$, (\ref{A4}) holds for $r>0$ small enough.

\smallskip
(\ref{B1}) Assume by contradiction that there exists a sequence
$u_n=u_n^++s_n\cg_{\omega_\alpha}\in X$ such that $\|u_n\|_X\to+\infty$ while $\|u_n^+\|+I(u_n)$ remains
bounded. Then $(u_n^+)_n$ is bounded and $|s_n|\to+\infty$. By \eqref{eq:radial-compact}, up to
a subsequence, $u_n^+$ converges a.e. in $\RN$. Since $\cg_{\omega_\alpha}>0$, it follows that
$|u_n|\ge|s_n|\cg_{\omega_\alpha}-|u_n^+|\to+\infty$ a.e. in $\RN$. By (\ref{wAR}),
$F(u_n)\to+\infty$ a.e., and Fatou's lemma gives $I(u_n)\ge\irn F(u_n)\,\dx\to+\infty$, a
contradiction.

\smallskip
(\ref{B2}) We prove \eqref{eq:B2} under the assumption $u_n^+\weakto u^+\ne0$. It suffices to
show that every subsequence has a further subsequence along which \eqref{eq:B2} holds. Given a
subsequence, by \eqref{eq:radial-compact} we may pass to a further subsequence such that
$u_n^+\to u^+$ a.e. in $\RN$. Write $\widetilde u_n=s_n\cg_{\omega_\alpha}$ with $s_n\in\C$. Passing again to a
subsequence, either $|s_n|\to+\infty$, and then $|u_n|\to+\infty$ a.e. in $\RN$, or
$s_n\to s\in\C$, and then $u_n\to u^++s\cg_{\omega_\alpha}$ a.e. in $\RN$; in the latter case the limit is
different from zero on a set of positive measure, because $u^+\notin\widetilde X$. In both cases,
there is a set $\Omega\subset\RN$ of positive measure such that
$\liminf_n|u_n(x)|>0$ for every $x\in\Omega$. Hence, $|t_nu_n|\to+\infty$ on $\Omega$ and, by
(\ref{wAR}),
\[
\frac{F(t_nu_n)}{t_n^2}=\frac{F(t_nu_n)}{|t_nu_n|^2}\,|u_n|^2\longrightarrow+\infty
\qquad\text{on }\Omega .
\]
Since $I(t_nu_n)\ge\irn F(t_nu_n)\,\dx$ and $F\ge0$, Fatou's lemma gives \eqref{eq:B2} along
this subsequence.

\smallskip
(\ref{B4}) Fix $u\in X$. The map
\[
h_u\colon\widetilde X\to\R,\qquad h_u(v)\coloneqq I(u+v)=\frac12a_\omega(\widetilde u+v)+\irn F(u+v)\,\dx,
\]
is strictly convex. Indeed, both terms are convex and the second one is strictly convex thanks to \cref{le:str_conv}. Now let $u\in\M$. By
\eqref{eq:Jprime-split}, $h_u'(0)[v]=I'(u)[v]=-J'(u)[v]=0$ for every $v\in\widetilde X$. Hence, $I(u)=h_u(0)<h_u(v)=I(u+v)$ for every
$v\in\widetilde X\setminus\{0\}$.
\end{proof}

By \cref{le:geom}, \cref{th:abstract} applies to $J$. In particular, the map $m\colon X^+\to\M$,
the reduced functional $\widetilde J=J\circ m$ and the level $c_\M>0$ are well defined, and
\begin{equation}\label{eq:m-ineq}
I\bigl(m(u)\bigr)\le I(u)\qquad\text{and}\qquad\widetilde J(u)\ge J(u)\qquad\text{for every }u\in X^+ .
\end{equation}
Note also that $J$ is even, and that $X^+$ is infinite-dimensional by
\cref{le:split}\,(\ref{split-norm}).


\begin{lemma}\label{le:bdd-conv}
Assume \textup{(\ref{cont})}--\textup{(\ref{infty})}. Let $(u_n)_n\subset X$ be a bounded sequence such that $J'(u_n)\to0$ in $X'$. Then, $(u_n)_n$ has
a subsequence which converges in $X$.
\end{lemma}

\begin{proof}
Passing to a subsequence, we may assume that $u_n\weakto u$ in $X$, $\widetilde u_n\to\widetilde u$ in the
finite-dimensional space $\widetilde X$, and, by \eqref{eq:radial-compact}, $u_n\to u$ in
$L^p(\RN)$; hence, also $u_n^+\to u^+$ in $L^p(\RN)$. By \eqref{eq:f-growth0} and H\"older's
inequality, for every $\eps>0$,
\begin{align*}
\Bigl|\irn\bigl(f(u_n)-f(u)\bigr)\overline{(u_n^+-u^+)}\,\dx\Bigr|
&\le\eps\bigl(\|u_n\|_2+\|u\|_2\bigr)\|u_n^+-u^+\|_2\\
&\quad+C_\eps\bigl(\|u_n\|_p^{p-1}+\|u\|_p^{p-1}\bigr)\|u_n^+-u^+\|_p\\
&\le C\eps+C_\eps\,o_n(1),
\end{align*}
with $C$ independent of $\eps$ and $n$. Letting first $n\to+\infty$ and then $\eps\to0$, we obtain
\begin{equation}\label{eq:nonlin-strong}
\re\irn\bigl(f(u_n)-f(u)\bigr)\overline{(u_n^+-u^+)}\,\dx\longrightarrow0 .
\end{equation}
On the other hand, by \eqref{eq:Jprime-split},
\[
\|u_n^+-u^+\|^2
=\bigl(J'(u_n)-J'(u)\bigr)[u_n^+-u^+]
+\re\irn\bigl(f(u_n)-f(u)\bigr)\overline{(u_n^+-u^+)}\,\dx .
\]
Here $J'(u_n)[u_n^+-u^+]\to0$ because $J'(u_n)\to0$ and $(u_n^+-u^+)_n$ is bounded, and
$J'(u)[u_n^+-u^+]\to0$ because $u_n^+-u^+\weakto0$ in $X$. By \eqref{eq:nonlin-strong}, we
conclude that $u_n^+\to u^+$ in $X^+$, and therefore $u_n\to u$ in $X$.
\end{proof}


\begin{lemma}\label{le:crit}
Assume \textup{(\ref{cont})}--\textup{(\ref{infty})}, \textup{(\ref{convexF})}, and \textup{(\ref{wAR})}. There exists $\kappa_0>0$ such that $\|u^+\|\ge\kappa_0$ for every
critical point $u\in X\setminus\{0\}$ of $J$; in
particular, $u\in\Ne$.
\end{lemma}

\begin{proof}
Let $u\in\widetilde X\setminus\{0\}$ and assume that $J'(u)=0$. Both $0$ and
$u$ belong to $\M$, and (\ref{B4}), applied at $0$ with $v=u$ and at $u$ with $v=-u$, gives
$I(0)<I(u)$ and $I(u)<I(0)$, a contradiction. Hence, every nontrivial critical point $u$
satisfies $u^+\ne0$, i.e., $u\notin\widetilde X$, and then $u\in\Ne$ by the definition
\eqref{eq:N}. Next, by convexity of $F$ and \eqref{eq:Jprime-split},
\[
\irn F(2u^+)\,\dx\ge\irn F(u)\,\dx+\re\irn f(u)\overline{(u^+-\widetilde u)}\,\dx
=\irn F(u)\,\dx+\|u^+\|^2+a_\omega(\widetilde u)\ge\|u^+\|^2 .
\]
On the other hand, by \eqref{eq:f-growth0} and the embeddings
$X\hookrightarrow L^2(\RN)\cap L^p(\RN)$, there exists $C>0$ such that
$\irn F(2u^+)\,\dx\le\frac12\|u^+\|^2+C\|u^+\|^p$. Hence
$\frac12\|u^+\|^2\le C\|u^+\|^p$ and, since $u^+\ne0$, we obtain
$\|u^+\|\ge\kappa_0\coloneqq (2C)^{-1/(p-2)}$.
\end{proof}

\subsection{The Palais--Smale condition and the proof of \texorpdfstring{\cref{th:indef}}{Theorem 1.4}}\label{subsec:PS}

\begin{lemma}\label{le:PS-indef}
Assume \textup{(\ref{cont})}--\textup{(\ref{ARF})}. Then, every
Palais--Smale sequence for $J$ is bounded in $X$. Consequently, $J$ satisfies the Palais--Smale
condition at every level $c\in\R$.
\end{lemma}

\begin{proof}
Let $(u_n)_n\subset X$ be such that
\[
J(u_n)\to c\in\R,\qquad J'(u_n)\to0\quad\text{in }X'.
\]
Suppose, by contradiction, that $R_n\coloneqq \|u_n\|_X\to+\infty$ along a subsequence, and put
$v_n\coloneqq u_n/R_n$. Passing to a subsequence, we may assume that $v_n\weakto v$ in $X$ and, by
\eqref{eq:radial-compact}, $v_n\to v$ a.e. in $\RN$. By (\ref{ARF}),
\begin{equation*}
J(u_n)-\frac12J'(u_n)[u_n]
=\irn\Bigl(\frac12f(u_n)\overline{u_n}-F(u_n)\Bigr)\dx
\ge\Bigl(\frac{\widetilde\gamma}{2}-1\Bigr)\irn F(u_n)\,\dx .
\end{equation*}
Since $(J(u_n))_n$ is bounded and $|J'(u_n)[u_n]|\le o_n(1)R_n$, dividing by $R_n^2$, we obtain
\begin{equation}\label{eq:FoverRn}
\frac1{R_n^2}\irn F(u_n)\,\dx\longrightarrow0 .
\end{equation}
Suppose that the set $\Omega\coloneqq \{x\in\RN:v(x)\ne0\}$ has positive measure. On $\Omega$ we have
$|u_n|=R_n|v_n|\to+\infty$; hence, by \cref{le:ass}\,(\ref{ass-AR}), (\ref{wAR}) holds and
$F(u_n)/R_n^2=\bigl(F(u_n)/|u_n|^2\bigr)|v_n|^2\to+\infty$, hence Fatou's lemma gives
\[
\liminf_{n\to+\infty}\frac1{R_n^2}\irn F(u_n)\,\dx
\ge\int_\Omega\liminf_{n\to+\infty}\frac{F(u_n)}{R_n^2}\,\dx=+\infty,
\]
contrary to \eqref{eq:FoverRn}. Therefore, $v=0$. Since $\widetilde X$ is finite-dimensional,
$\widetilde v_n\to0$ in $\widetilde X$, and therefore $\|v_n^+\|\to1$ and
$a_\omega(\widetilde v_n)\to0$. Dividing \eqref{eq:J-BM-form} by $R_n^2$ and using
\eqref{eq:FoverRn}, we obtain
\[
0=\lim_{n\to+\infty}\frac{J(u_n)}{R_n^2}
=\frac12\lim_{n\to+\infty}\bigl(\|v_n^+\|^2-a_\omega(\widetilde v_n)\bigr)=\frac12,
\]
a contradiction. Thus, $(u_n)_n$ is bounded in $X$, and the last assertion follows from
\cref{le:bdd-conv}.
\end{proof}

\begin{proof}[Proof of \cref{th:indef}]
(\ref{th:indef-mult})
By \cref{le:ass,le:geom,le:PS-indef}, it follows from \cref{th:abstract}\,(\ref{abs-c})--(\ref{abs-mult}).

\smallskip\noindent(\ref{th:indef-le})
Let $\mathcal K\coloneqq \{u\in X\setminus\{0\}:J'(u)=0\}$, which is nonempty by (\ref{th:indef-mult}). For every
$u\in\mathcal K$, by (\ref{ARF}) and since $F\ge0$,
\[
J(u)=J(u)-\frac12J'(u)[u]\ge\Bigl(\frac{\widetilde\gamma}{2}-1\Bigr)\irn F(u)\,\dx\ge0 .
\]
Therefore, $c_0\coloneqq \inf_{\mathcal K}J\in[0,c_\M]$. Let $(v_n)_n\subset\mathcal K$ be such that
$J(v_n)\to c_0$. Then $(v_n)_n$ is a Palais--Smale sequence and, by \cref{le:PS-indef}, up to a
subsequence, $v_n\to u_0$ in $X$. By continuity, $J(u_0)=c_0$ and $J'(u_0)=0$, while
\cref{le:crit} gives $\|u_0^+\|=\lim_n\|v_n^+\|\ge\kappa_0>0$. Hence
$u_0\in\mathcal K$ and $J(u_0)=\min_{\mathcal K}J$. If $J(u_0)=0$, the estimate above gives
$F(u_0)=0$ almost everywhere. Since $F\ge0$, every zero of $F$ is a minimum point of $F$, so that
\eqref{eq:gradF} gives $f(u_0)=0$ almost everywhere. Testing the weak equation with $u_0^+$
then yields $0=Q_\omega(u_0,u_0^+)=\|u_0^+\|^2$, contradicting $\|u_0^+\|\ge\kappa_0$.
Thus $0<J(u_0)=c_0\le c_\M$. By \cref{le:C1}, $\mathcal K$ consists of all nontrivial
radial weak solutions of \eqref{eq}, which proves (\ref{th:indef-le}).

\smallskip\noindent(\ref{th:indef1})-(\ref{th:indef2})
Assertion (\ref{th:indef1}) follows from
\cref{co:strong}, and assertion (\ref{th:indef2}) from
\cref{pr:q-no-tr}.
\end{proof}

\subsection{The Cerami condition and the proof of \texorpdfstring{\cref{th:le}}{Theorem 1.5}}\label{subsec:Cerami}

The next lemma adapts the pointwise argument of \cite[Proposition~4.1]{MSSz} to prove
(\ref{I8}) for every $u\in X$ under the assumptions of \cref{th:le}.

\begin{lemma}\label{le:le}
Assume \textup{(\ref{cont})}--\textup{(\ref{infty})}, and \textup{(\ref{str_mon})}. Then, \eqref{eq:I8} is satisfied by every $u\in X$,
$v\in\widetilde X$ and $t\ge0$.
\end{lemma}

\begin{proof}
Since $a_\omega$ is a quadratic form on $\widetilde X$, a direct computation shows that
\begin{equation*}
I(u)-I(tu+v)+I'(u)\Bigl[\frac{t^2-1}{2}\,u+tv\Bigr]
=-\frac12a_\omega(v)+\irn\Phi_{u(x)}\bigl(t,v(x)\bigr)\,\dx
\le\irn\Phi_{u(x)}\bigl(t,v(x)\bigr)\,\dx,
\end{equation*}
where, for $a,b\in\C$ and $t\ge0$,
\begin{equation*}
\Phi_a(t,b)\coloneqq F(a)-F(ta+b)+\re\Bigl\{f(a)\Bigl(\frac{t^2-1}{2}\,\overline a+t\,\overline b\Bigr)\Bigr\}.
\end{equation*}
Hence, it suffices to prove that $\Phi_a(t,b)\le0$ for all $a,b\in\C$ and $t\ge0$.

Observe that (\ref{str_mon}) and \cref{rem:ass} imply that the map 
$$
[0,+\infty) \ni t \mapsto F(\sqrt{t}) \in \R
$$
is convex. Thus, thanks to the gauge invariance in (\ref{cont}),
$$
F(w) \geq F(z) + \frac12 \frac{f(|z|)}{|z|} \left( |w|^2 - |z|^2 \right) \quad \mbox{for } w,z \in \C.
$$
Taking $z = a$ and $w=ta+b$ we obtain
\begin{equation*}
\Phi_a (t,b) \leq - \frac12 \frac{f(|a|)}{|a|} \left( |ta+b|^2 - |a|^2 \right) + \frac{t^2-1}{2} f(a) \overline{a} +t \re\Bigl\{f(a)\overline b\Bigr\} = - \frac12 \frac{f(|a|)}{|a|} |b|^2 \leq 0.\qedhere
\end{equation*}
\end{proof}

\begin{lemma}\label{le:Cerami}
Assume \textup{(\ref{cont})}--\textup{(\ref{infty})}, \textup{(\ref{str_mon})}-, and \textup{(\ref{wAR})}. Then, $c_\M=\inf_{\Ne}J>0$, there exists a Cerami sequence for
$\widetilde J$ at the level $c_\M$, and $\widetilde J$ satisfies the Cerami condition at every
level $c\in\R$, i.e., every sequence $(u_n^+)_n\subset X^+$ such that
\begin{equation}\label{eq:Cerami-seq}
\widetilde J(u_n^+)\to c\qquad\text{and}\qquad(1+\|u_n^+\|)\,\|\widetilde J'(u_n^+)\|_{(X^+)'}\to0
\end{equation}
has a convergent subsequence.
\end{lemma}

\begin{proof}
The first two assertions follow from \cref{le:geom,le:le} and
\cref{th:abstract}\,(\ref{abs-I8}). Let $(u_n^+)_n\subset X^+$ satisfy \eqref{eq:Cerami-seq},
and set $u_n\coloneqq m(u_n^+)=u_n^++\widetilde u_n\in\M$. By \cref{th:abstract}\,(\ref{abs-m}) and
\eqref{eq:M},
\begin{equation}\label{eq:Cerami-J}
J(u_n)\to c,\qquad J'(u_n)[v]=\widetilde J'(u_n^+)[v^+]\quad\text{for every }v\in X .
\end{equation}

We first show that $(u_n^+)_n$ is bounded.
Assume by contradiction that $\|u_n^+\|\to+\infty$ along a subsequence, and let
$v_n\coloneqq u_n/\|u_n^+\|$, so that $\|v_n^+\|=1$. Passing to a subsequence, we may assume that $v_n^+\weakto v^+$ in
$X^+$.

Suppose first that $v^+=0$, and fix $s>0$. Following \cite[Lemma~4.7]{MSSz}, we apply \cref{le:le} with $u=u_n$,
$t=t_n\coloneqq s/\|u_n^+\|$ and $v=-t_n\widetilde u_n$, so that
\[
tu+v=t_nu_n^+=sv_n^+\qquad\text{and}\qquad
w_n\coloneqq \frac{t^2-1}{2}\,u+tv=\frac{t_n^2-1}{2}\,u_n-t_n^2\,\widetilde u_n .
\]
We obtain $I(sv_n^+)\ge I(u_n)+I'(u_n)[w_n]$. Since $w_n^+=\frac{t_n^2-1}{2}u_n^+$, by
\eqref{eq:J-BM-form} and \eqref{eq:Jprime-split} this inequality can be written as
\[
J(sv_n^+)\le J(u_n)+J'(u_n)[w_n],
\]
and, by \eqref{eq:Cerami-J}, $J'(u_n)[w_n]=\frac{t_n^2-1}{2}\,\widetilde J'(u_n^+)[u_n^+]$.
Therefore
\[
J(u_n)\ge J(sv_n^+)+\frac{1-t_n^2}{2}\,\widetilde J'(u_n^+)[u_n^+] .
\]
The last term tends to zero because $t_n\to0$ and
$|\widetilde J'(u_n^+)[u_n^+]|\le\|\widetilde J'(u_n^+)\|_{(X^+)'}\|u_n^+\|\to0$ by
\eqref{eq:Cerami-seq}. Moreover, $(v_n^+)_n$ is bounded in $L^2(\RN)$, and, by
\eqref{eq:radial-compact}, $v_n^+\to0$ in $L^p(\RN)$; hence \eqref{eq:f-growth0} gives
$\limsup_n\irn F(sv_n^+)\,\dx\le C\eps s^2$ for every $\eps>0$, that is,
$\irn F(sv_n^+)\,\dx\to0$. Consequently,
\[
c=\lim_{n\to+\infty}J(u_n)\ge\lim_{n\to+\infty}\Bigl(\frac{s^2}{2}-\irn F(sv_n^+)\,\dx\Bigr)=\frac{s^2}{2}
\]
for every $s>0$, which is impossible.

Suppose now that $v^+\ne0$. Then, \eqref{eq:B2}, applied to $t_n\coloneqq \|u_n^+\|$ and to the sequence
$(v_n)_n$, gives $I(u_n)/\|u_n^+\|^2\to+\infty$, which contradicts
\[
\frac12-\frac{I(u_n)}{\|u_n^+\|^2}=\frac{J(u_n)}{\|u_n^+\|^2}\longrightarrow0 .
\]
Hence, $(u_n^+)_n$ is bounded.

By \eqref{eq:m-ineq} and \eqref{eq:f-growth0}, $I(u_n)\le I(u_n^+)=\irn F(u_n^+)\,\dx$ is
bounded, and (\ref{B1}) implies that $(u_n)_n$ is bounded in $X$. Moreover, by
\eqref{eq:Cerami-J}, $\|J'(u_n)\|_{X'}\le C\|\widetilde J'(u_n^+)\|_{(X^+)'}\to0$. By
\cref{le:bdd-conv}, $(u_n)_n$ has a subsequence which converges in $X$, and so does
$(u_n^+)_n$ in $X^+$.
\end{proof}

\begin{proof}[Proof of \cref{th:le}]
Observe that by \cref{rem:ass} (c), (\ref{convexF}) holds.
By \cref{le:Cerami}, $\widetilde J$ has a critical point $u_1^+\in X^+$ with
$\widetilde J(u_1^+)=c_\M=\inf_{\Ne}J>0$, and $u_1\coloneqq m(u_1^+)$ is a critical point of $J$ with
$J(u_1)=c_\M$, by \cref{th:abstract}\,(\ref{abs-m}). Since every nontrivial critical point of
$J$ belongs to $\Ne$ by \cref{le:crit}, $u_1$ has the least energy among the
nontrivial radial weak solutions of \eqref{eq}.

To obtain multiplicity,
we will apply the fountain theorem with the Cerami condition \cite[Theorem 2.9]{Liu2010} (see also
\cite{Bartsch}) to the even functional
$\widetilde J\in\mathcal C^1(X^+,\R)$. Since $X^+$ is
separable, we can choose an orthonormal basis $(w_j)_{j\ge1}$ of $X^+$ and define, for $n\ge1$,
\begin{equation*}
Y_n\coloneqq \Span\{w_1,\dots,w_n\}\qquad\text{and}\qquad
Z_n\coloneqq \overline{\Span\{w_j:j\ge n\}} .
\end{equation*}
By \cref{le:Cerami}, the Cerami condition holds. It remains to show that for every $n\ge1$ there exist
$\rho_n>r_n>0$ such that
\begin{enumerate}[label=(\arabic{*}),ref=\arabic{*}]
	\item\label{fountain1} $\inf\bigl\{\widetilde J(u):u\in Z_n,\ \|u\|=r_n\bigr\}\to+\infty$ as
	$n\to+\infty$;
	\item\label{fountain2} $\max\bigl\{\widetilde J(u):u\in Y_n,\ \|u\|=\rho_n\bigr\}\le0$.
\end{enumerate}

To prove (\ref{fountain1}), let $K>0$ be such that $\|v\|_2^2\le K\|v\|^2$ for all $v\in X^+$,
and define
\begin{equation*}
\beta_n\coloneqq \sup\bigl\{\|v\|_p:v\in Z_n,\ \|v\|=1\bigr\}>0 .
\end{equation*}
Fix $\eps\in\bigl(0,(\frac12-\frac1p)\frac1K\bigr)$ and let $C_\eps>0$ be such that
\eqref{eq:f-growth0} holds. Set $r_n\coloneqq (pC_\eps\beta_n^p)^{-1/(p-2)}$. By \eqref{eq:m-ineq}, for
every $u\in Z_n$ with $\|u\|=r_n$,
\begin{align*}
\widetilde J(u)\ge J(u)&=\frac12\|u\|^2-\irn F(u)\,\dx
\ge\frac12\|u\|^2-\eps\|u\|_2^2-C_\eps\|u\|_p^p\\
&\ge\Bigl(\frac12-K\eps\Bigr)\|u\|^2-C_\eps\beta_n^p\|u\|^p
=\Bigl(\frac12-K\eps-\frac1p\Bigr)r_n^2 .
\end{align*}
For every $n\ge1$ there exists $v_n\in Z_n$ such that $\|v_n\|=1$ and
$\|v_n\|_p>\beta_n/2$. By the definition of $Z_n$, $v_n\weakto0$ in $X^+$; hence,
$\|v_n\|_p\to0$ by \eqref{eq:radial-compact}, so that $\beta_n\to0$, $r_n\to+\infty$, and
(\ref{fountain1}) is proved.

To prove (\ref{fountain2}), it suffices to show that $\widetilde J(u)\to-\infty$ as
$\|u\|\to+\infty$, $u\in Y$, for every finite-dimensional subspace $Y\subset X^+$. Let
$(u_n)_n\subset Y$ be such that $t_n\coloneqq \|u_n\|\to+\infty$. Along a subsequence, $u_n/t_n$
converges in $X^+$ to a unit vector, and (\ref{B2}), applied to the sequence
$(m(u_n)/t_n)_n$, yields
\[
\frac{\widetilde J(u_n)}{t_n^2}=\frac12-\frac{I\bigl(m(u_n)\bigr)}{t_n^2}\longrightarrow-\infty .
\]
Thus, (\ref{fountain2}) holds with $Y=Y_n$ and $\rho_n>r_n$ large enough.

By \cite[Theorem 2.9]{Liu2010}, $\widetilde J$ has a sequence of critical points whose critical values
tend to $+\infty$. By \cref{th:abstract}\,(\ref{abs-m}), their images under $m$ are critical
points of $J$ with the same critical values.

Finally, as in the proof of \cref{th:indef}, the last assertion follows from \cref{co:strong} and
\cref{pr:q-no-tr}.
\end{proof}

\textbf{Acknowledgements.}
B.~B. was partly supported by the National Science Centre,
Poland (Grant No. 2022/47/D/ST1/00487). J.~M. was partly supported by the National Science Centre, Poland (Grant No. 2025/57/B/ST1/04804). A.~P. and J.~S. are members of GNAMPA (INdAM) and were partly supported by the GNAMPA group project \#CUP
E53C25002010001\#. A.~P. was also partly supported by the Italian Ministry of
University and Research under the Program Department of Excellence L. 232/2016 (CUP
D93C23000100001).

\textbf{Data availability.}
The manuscript has no associated data.

\textbf{Conflict of interest.}
The authors declare no conflict of interest.

\textbf{AI statement.} The authors used AI tools (Anthropic Claude,
OpenAI ChatGPT) to assist with manuscript editing and final verification
of the mathematical arguments developed by the authors. The authors take
full responsibility for the mathematical correctness and final content
of the manuscript.

\end{document}